\documentclass[11pt,a4paper,reqno]{amsart}
\usepackage[a4paper,margin=29mm,includeheadfoot,headheight=14pt,headsep=16pt,footskip=22pt]{geometry}
\usepackage{amssymb}
\usepackage[hidelinks]{hyperref}
\hypersetup{pdfauthor={TianChi Huang},pdftitle={Mean gap exponents and irrationality measures in two-generator semigroups}}
\newtheorem{theorem}{Theorem}[section]
\newtheorem{corollary}[theorem]{Corollary}
\newtheorem{lemma}[theorem]{Lemma}
\numberwithin{equation}{section}
\newcommand{\NN}{\mathbb{N}_0}
\newcommand{\ZZ}{\mathbb{Z}}
\newcommand{\RR}{\mathbb{R}}
\newcommand{\LL}{\mathcal{L}}
\newcommand{\e}{\mathrm{e}}

\newcommand{\abs}[1]{\lvert #1\rvert}
\newcommand{\arx}[1]{\href{https://arxiv.org/abs/#1}{arXiv:#1}}
\newcommand{\code}[1]{\texttt{#1}}
\makeatletter
\renewcommand{\@settitle}{%
  \vspace*{-34pt}%
  \begingroup\centering\normalfont\LARGE\bfseries
  \baselineskip=21pt
  \@title\par\endgroup}
\renewcommand{\@setauthors}{%
  \vskip 17pt
  \begingroup\centering\normalfont\large
  \authors\par\endgroup}
\renewenvironment{abstract}{%
  \global\setbox\abstractbox=\vtop\bgroup
  \normalfont\small\baselineskip=13.5pt
  \hyphenpenalty=10000 \binoppenalty=10000 \relpenalty=10000
  \leftskip=1.4em \rightskip=1.4em \parindent=0pt
  {\centering\normalsize\bfseries\abstractname\par}\nobreak\vskip 6pt
  \noindent\ignorespaces
}{\par\egroup}
\renewcommand{\@setabstracta}{%
  \ifvoid\abstractbox\else
    \vskip 18pt\box\abstractbox\prevdepth\z@
  \fi}
\renewcommand{\section}{\@startsection{section}{1}\z@
  {.85\linespacing \@plus .4\linespacing}
  {.55\linespacing}
  {\normalfont\large\bfseries\centering}}
\def\ps@paper{%
  \ps@headings
  \def\@evenhead{\normalfont\footnotesize\rlap{\thepage}\hfil\leftmark\hfil}%
  \def\@oddhead{\normalfont\footnotesize\hfil\rightmark\hfil\llap{\thepage}}}
\makeatother
\begin{document}
\title[Mean gap exponents in two-generator semigroups]{Mean gap exponents and irrationality measures\\ in two-generator semigroups}
\author[TianChi Huang]{TianChi Huang}
\date{17 December 2026}
\subjclass[2020]{Primary 11J04, 11J82. Secondary 11B83, 11N25}
\keywords{Irrationality exponent, gap distribution, multiplicative semigroups}
\begin{abstract}
Let $0<\alpha<1$ be irrational and $Q>1$. Arrange the numbers
$Q^{a\alpha+b}$, with $a,b$ nonnegative integers, in increasing order
as $(x_i)$.
We average the nonnegative values of
$\log(x_i/(x_{i+1}-x_i))/\log\log x_i$ over $x_i>\e$ up to index $k$.
The lower and upper limits of these averages are $1$ and
$\mu(\alpha)-1$, respectively, where $\mu$ is the irrationality
exponent and may be infinite. Thus convergence characterizes
$\mu(\alpha)=2$. The proof uses lattice translations and rational
approximation. For two fixed primes, a theorem of OpenAI on real
curve periods gives the required irrationality exponent, answering
Question~4.1 of Languasco, Luca, Moree and Togb\'e. The general
theorem and the prime application are formalized in Lean.
\end{abstract}
\maketitle
\markboth{TianChi Huang}{Mean gap exponents in two-generator semigroups}

\section{The mean gap exponent}\label{sec:intro}

A good rational approximation to an irrational number $\alpha$
produces a small difference between two elements of
$\LL_\alpha=\{a\alpha+b:a,b\in\NN\}$, where $\NN=\{0,1,\ldots\}$.
How much of this approximation survives averaging over consecutive
gaps? A single exceptional gap might have little effect. The key
observation is that the same small displacement is available at
almost every point of a suitably chosen initial segment.

Fix $Q>1$ and an irrational $0<\alpha<1$. Write
\[
  0=t_0<t_1<\cdots \quad (t_i\in\LL_\alpha),\qquad
  x_i=Q^{t_i},\qquad h_i=t_{i+1}-t_i,
\]
where the enumeration includes every element of $\LL_\alpha$.

All logarithms are natural. For $x_i>\e$ put
\begin{equation}\label{eq:R}
 R_i=\frac{\log\bigl(x_i/(x_{i+1}-x_i)\bigr)}{\log\log x_i}
     =\frac{-\log(Q^{h_i}-1)}{\log(t_i\log Q)} .
\end{equation}
Define
\begin{equation}\label{eq:A}
 J_k=\{0\le i\le k:x_i>\e,\ R_i\ge0\},\qquad
 A_k=\frac{1}{\#J_k}\sum_{i\in J_k}R_i .
\end{equation}
We set an empty mean equal to zero. The cutoff keeps the denominator
positive for every choice of $Q$. Lemma~\ref{lem:kept} shows that
all sufficiently large indices are retained.

Write $\mu(\alpha)$ for the supremum of the real $w$ for which
\begin{equation}\label{eq:mu}
 0<\abs{\alpha-m/n}<n^{-w}
\end{equation}
holds for infinitely many positive integers $n$, with some $m\in\ZZ$
depending on $n$. We do not require the fractions to be reduced.
Dirichlet's theorem gives $\mu(\alpha)\ge2$.

\begin{theorem}\label{thm:main}
Let $0<\alpha<1$ be irrational and let $Q>1$. Then
\begin{equation}\label{eq:limits}
 \liminf_{k\to\infty} A_k=1,\qquad
 \limsup_{k\to\infty} A_k=\mu(\alpha)-1 .
\end{equation}
The second equality holds in the extended real line. In particular,
$A_k$ has a finite limit if and only if $\mu(\alpha)=2$, and then its
limit is $1$.
\end{theorem}

When $\mu(\alpha)=+\infty$, the averages are unbounded along one
subsequence and return arbitrarily close to $1$ along another.
The theorem places no restriction on the growth of the partial
quotients of $\alpha$.

\subsection*{The motivating problem}
Languasco, Luca, Moree and Togb\'e~\cite[Section~4.3]{LLMT} ask about
the existence of the limiting mean for two fixed primes. They give
eventual bounds in their Lemma~4.1 and report numerical evidence
for convergence.
For primes $p<q$, enumerate $\{p^a q^b:a,b\in\NN\}$ as
$1=n_0<n_1<\cdots$. Put
\begin{equation}\label{eq:llmt}
 \rho_i=\frac{\log(n_i/(n_{i+1}-n_i))}{\log\log n_i}\quad(i\ge1),
 \qquad I_k=\{1\le i\le k:\rho_i\ge0\}.
\end{equation}
We write $B_k$ for their $\mu(p,q;k)$ to distinguish it from the
irrationality exponent. We use the same empty-mean convention as in~\eqref{eq:A}.

\begin{corollary}[Answer to Question~4.1 of {\cite{LLMT}}]\label{cor:prime}
For every fixed pair of primes $p<q$,
\[
 B_k=\frac{1}{\#I_k}\sum_{i\in I_k}\rho_i\ \longrightarrow\ 1 .
\]
\end{corollary}

The arithmetic input to this corollary is OpenAI's theorem on
irrational real curve periods~\cite{OAI}. It is used only in
Section~\ref{sec:prime}. Theorem~\ref{thm:main} is elementary.

\subsection*{Related work and scope}
Tijdeman~\cite{Tij73,Tij74} established effective bounds for gaps
between integers with prime divisors in a fixed finite set. For two
primes, the continued-fraction argument in~\cite[pp.~160--161]{Tij74}
connects the growth of convergent denominators with upper bounds for
individual gaps. B\'erczes, Dujella and Hajdu~\cite[Theorems~2.2 and
2.3]{BDH} describe consecutive elements by one-sided approximations.
For the generators $2$ and $3$, see also Fan, H.~Queff\'elec and
M.~Queff\'elec~\cite[Theorem~2.4]{FQQ}. Explicit bounds for general
prime pairs appear in~\cite[Theorem~1.3]{LLMT}.

There is a second description of the gaps. In the interval
$[j,j+1)$, $j\in\NN$, we have
\[
 \LL_\alpha\cap[j,j+1)
 =\{j+\{a\alpha\}:0\le a\le\lfloor(j+1)/\alpha\rfloor,\ a\in\NN\},
\]
where braces inside the set denote fractional parts. Indeed, the
second coordinate must equal $j-\lfloor a\alpha\rfloor$. Adjoining
$j+1$ gives the final right gap as well. The three-distance theorem
therefore gives the lengths and their multiplicities in each such
interval. See Beresnevich and Leong~\cite[Theorem~3]{BL}. The
same additive set occurs in the study of two-dimensional harmonic
oscillators, where one studies level spacings in energy windows
\cite[Section~1]{HR}. In particular, Greenman~\cite[Section~3]{Greenman}
averages spacing distributions at energies $U=\e^W$ with respect to
$W$. This weights the energy scales differently from~\eqref{eq:A}.

The statistic in~\eqref{eq:A} gives equal weight to retained starting
points throughout an initial segment. For some $\alpha$ the normalized values $R_i$ are
unbounded. Knowing that such values occur does not determine how
much they contribute to the mean. Our contribution is the pair of exact limits in
\eqref{eq:limits}, including the converse implication from convergence
of the mean to $\mu(\alpha)=2$. The argument below controls the whole
initial segment at once, using classical approximation estimates.
It gives no effective rate for Corollary~\ref{cor:prime}.

\section{From lattice points to means}\label{sec:means}

Set $L=\log Q>0$ and $c=\log L$. We use $t$ for a point of
$\LL_\alpha$ and $h(t)$ for the distance to the next point.
Write
\[
 S_T=\{(a,b)\in\NN^2:a\alpha+b\le T\}.
\]
The representation of each $t$ is unique by irrationality, and
$S_T$ is finite since $a\le T/\alpha$ and $b\le T$. The point $t+1$
is available, so a least point strictly above $t$ exists and
$0<h(t)\le1$. These facts justify the enumeration in
Section~\ref{sec:intro} and give $t_i\to\infty$.

Let $M(T)$ be the mean formed as in~\eqref{eq:A} from starting
points $t\le T$. The successor is taken in the full set $\LL_\alpha$,
even for the last point below the cutoff. We have
\begin{equation}\label{eq:cutoff}
 M(T)=A_k \quad\text{whenever}\quad t_k\le T<t_{k+1}.
\end{equation}
Consequently the two choices of cutoff yield the same lower and upper
limits. For $tL>1$ put
\[
 H(t)=\log t+c,\qquad N(t)=-\log(Q^{h(t)}-1),\qquad R(t)=N(t)/H(t).
\]
Since $Lh\le \e^{Lh}-1\le QLh$ for $0<h\le1$, we have
\begin{equation}\label{eq:compare}
 -\log h(t)-c-L\le N(t)\le-\log h(t)-c .
\end{equation}
There is a constant $W=W(\alpha,Q)$ with
\begin{equation}\label{eq:W}
 0<H(t)^{-1}\le W\quad(tL>1).
\end{equation}
Indeed, $H(t)\ge1$ for $tL\ge\e$ and there are only finitely many
points with $1<tL<\e$.

\begin{lemma}\label{lem:kept}
For all sufficiently large $i$, we have $x_i>\e$ and $R_i\ge0$.
\end{lemma}
\begin{proof}
Choose a reduced fraction $u/d$ with $|\alpha-u/d|<d^{-2}$ and
$d>3L/\log 2$. Such denominators are arbitrarily large by Dirichlet's
theorem and irrationality. For $t\ge d$ set $j=\lfloor td\rfloor+2$,
choose $0\le a<d$ with $au\equiv j\pmod d$, and put $b=(j-au)/d$.
Then
\[
 a\alpha+b-t=\frac{j-td}{d}+a(\alpha-u/d).
\]
The first summand lies in $(1/d,2/d]$ and the second has absolute
value less than $1/d$. Thus $0<a\alpha+b-t\le3/d$ and $b>0$,
since $a\alpha<d\le t$. It follows that $Q^{h(t)}<2$, so $R(t)>0$
once $tL>1$.
\end{proof}

Fix $0<\beta<1$ and put $D=T^\beta$. Call a point of $S_T$
interior if $a>D$ and $b>D$. Write $E_T$ for the other points.
Throughout a limiting argument $\alpha,Q,\beta$ are fixed.
For $T\ge1$, the square $[0,T/2]^2$ supplies at least $T^2/4$
integer points of $S_T$. The two boundary strips give
\begin{equation}\label{eq:edge}
 \#E_T\le(D+1)(T+1)+(T/\alpha+1)(D+1),
 \qquad \#E_T\log T=o(T^2).
\end{equation}
In particular there are at least $T^2/8$ interior points for large $T$.
Their denominators satisfy
\begin{equation}\label{eq:den}
 \beta\log T+c\le H(t)\le\log T+c .
\end{equation}

\begin{lemma}[Translation]\label{lem:move}
Suppose $d,u$ are integers with $1\le d\le D$ and $0\le u\le D$.
Every interior point $t$ satisfies $h(t)\le |d\alpha-u|$.
For all sufficiently large $T$, every interior point is retained.
\end{lemma}
\begin{proof}
If $d\alpha>u$, replace $(a,b)$ by $(a+d,b-u)$. Otherwise replace
it by $(a-d,b+u)$. Both coordinates are nonnegative, and the
increase in height is $|d\alpha-u|$.

For the second assertion, let $m=\lfloor D\rfloor$. Dirichlet's
theorem gives $1\le d\le m$ and an integer $u$ such that
\[
 0<|d\alpha-u|\le 1/(m+1)\le D^{-1}.
\]
For example, two adjacent points among the $m+1$ fractional parts
of $j\alpha$, $0\le j\le m$, on the circle are within $1/(m+1)$.
As $0<d\alpha<d$ and the error is less than $1$, we have
$0\le u\le d$. Now~\eqref{eq:compare} gives
$N(t)\ge\beta\log T-c-L$ on the interior. This and the lower bound
in~\eqref{eq:den} are eventually positive.
\end{proof}

\begin{lemma}[Mean estimates]\label{lem:mean}
Fix $r>0$ and let $T$ tend to infinity through any unbounded set of
positive real values.
\begin{enumerate}
\item[\textup{(i)}] If at each such sufficiently large $T$ there are
$d,u$ as in Lemma~\ref{lem:move} with $|d\alpha-u|\le T^{-r}$, then
$\liminf M(T)\ge r$ along this set.
\item[\textup{(ii)}] If there is a constant $C$ such that at each
such sufficiently large $T$,
\begin{equation}\label{eq:sep}
 -\log h(t)\le r\log T+C\qquad(t\in\LL_\alpha,\ t\le T),
\end{equation}
then $\limsup M(T)\le r/\beta$ along this set.
\end{enumerate}
\end{lemma}
\begin{proof}
By Lemma~\ref{lem:move}, at least $T^2/8$ points are retained for
all large $T$. In~(i) every interior point satisfies
\[
 R(t)\ge \frac{r\log T-c-L}{\log T+c}
\]
once the numerator on the right is positive. The proportion of
retained points in $E_T$ tends to zero by~\eqref{eq:edge}, and their
contributions are nonnegative. This proves~(i).

In~(ii), on the interior we have
\[
 R(t)\le\frac{r\log T+C-c}{\beta\log T+c}.
\]
A bound on the number of boundary points alone would not suffice
here. By~\eqref{eq:compare} and~\eqref{eq:W}, every retained point in
$E_T$ contributes at most $W(r\log T+C-c)$ to the sum. The total
contribution of these points to the mean is therefore
$O(T^{\beta-1}\log T)=o(1)$ by~\eqref{eq:edge}. This gives~(ii).
\end{proof}

\section{Proof of Theorem~\ref{thm:main}}\label{sec:proof}

We first prove the lower limit formula. The Dirichlet approximation
in Lemma~\ref{lem:move} works for every sufficiently large $T$.
Lemma~\ref{lem:mean}(i) with $r=\beta$ gives
$\liminf_{T\to\infty}M(T)\ge\beta$. We can take $\beta$ arbitrarily
close to $1$.

\begin{lemma}[Separation at selected heights]\label{lem:det}
For arbitrarily large $T$ we have
\[
 h(t)\ge\frac{\alpha}{8T}
 \qquad(t\in\LL_\alpha,\ t\le T).
\]
\end{lemma}
\begin{proof}
Take a reduced fraction $u/d$ with $|\alpha-u/d|<d^{-2}$ and put
$T=\alpha d/4$. Take $d$ large enough that $T\ge1$. Write
$t=a\alpha+b$ and $t+h(t)=a'\alpha+b'$. With $m=a'-a$ and $n=b-b'$,
\[
 h(t)=m\alpha-n,\qquad
 |m|\le (T+1)/\alpha\le d/2 .
\]
If $m u-n d=0$, then $d\mid m$ and so $m=n=0$, contradicting
$h(t)>0$. Consequently
\[
 1\le |m u-n d|
 \le d\,h(t)+|m|\,|d\alpha-u|
 \le d\,h(t)+\tfrac12 .
\]
Thus $h(t)\ge1/(2d)=\alpha/(8T)$. The available $d$ are unbounded.
\end{proof}

At these heights~\eqref{eq:sep} holds with $r=1$ and $C=\log(8/\alpha)$.
By Lemma~\ref{lem:mean}(ii) the lower limit over all $T$ is at most
$1/\beta$. Letting $\beta\uparrow1$ proves the first equality
in~\eqref{eq:limits}, in view of~\eqref{eq:cutoff}.

\subsection*{The upper limit}
Suppose first that $\mu(\alpha)$ is finite. Fix $s>\mu(\alpha)-1$.
There exists an integer $K\ge1$ such that
$|\alpha-u/d|\ge d^{-(1+s)}$ for all integers $u$ and $d\ge K$.
Applying this bound to $Ku,Kd$ gives
\begin{equation}\label{eq:control}
 |d\alpha-u|\ge K^{-(1+s)}d^{-s}
 \qquad(d\ge1,\ u\in\ZZ).
\end{equation}
For $1\le t\le T$, write $h(t)=m\alpha-n$ as in
Lemma~\ref{lem:det}, now with $|m|\le2t/\alpha$.
If $m\ne0$, \eqref{eq:control} with $d=|m|$ gives
$h(t)\ge K^{-(1+s)}(2t/\alpha)^{-s}$. The same bound holds for
$m=0$ since the gap is then a positive integer.
Enlarging the constant in~\eqref{eq:sep} to cover the finitely many
$t<1$, we obtain
\[
 \limsup_{T\to\infty} M(T)\le s/\beta
\]
from Lemma~\ref{lem:mean}(ii). First let $\beta\uparrow1$ and
then $s\downarrow\mu(\alpha)-1$.

For the reverse bound take any $r>1$ for which~\eqref{eq:mu}
holds infinitely often with $w=1+r$. There are arbitrarily large
integers $d$ with
\[
 0<|d\alpha-u|<d^{-r},\qquad 0\le u\le d.
\]
For each such $d$ take $T=d^{1/\beta}$. Now $D=T^\beta=d$, so the
translation in Lemma~\ref{lem:move} applies to all interior points.
It increases their heights by less than $T^{-\beta r}$. Hence
Lemma~\ref{lem:mean}(i) yields
\[
 \limsup_{T\to\infty} M(T)\ge\beta r.
\]
Letting $\beta\uparrow1$ gives a lower bound of $r$ for each
admissible $r>1$. The lower limit already gives the bound $1$.
Taking the supremum in~\eqref{eq:mu} now proves the required lower
bound, even if $\mu(\alpha)=+\infty$. This argument does not require
the supremum to be attained. Equation~\eqref{eq:cutoff} proves the
second formula of Theorem~\ref{thm:main}. The assertion about
convergence follows immediately. \hfill$\square$

\section{The two-prime application}\label{sec:prime}

Let $F$ be the field
generated over $\overline{\mathbb Q}$ by iterated integrals of
regular algebraic one-forms on smooth affine curves over
$\overline{\mathbb Q}$, along piecewise $C^1$ paths with algebraic
endpoints. The real curve-period approximation theorem of
OpenAI~\cite{OAI} states, in the part we use, that
\begin{equation}\label{eq:oai}
 \xi\in F\cap\RR,\quad \xi\notin\mathbb Q
 \quad\Longrightarrow\quad \mu(\xi)=2 .
\end{equation}
Here $\mu$ is defined as in~\eqref{eq:mu}.

\begin{proof}[Proof of Corollary~\ref{cor:prime}]
On the multiplicative group the regular form $\mathrm{d}z/z$ gives
$\log p$ and $\log q$ by integration along the positive real axis
from $1$ to $p$ and $q$, respectively. Thus
$\alpha=\log p/\log q$ belongs to $F$. We have $0<\alpha<1$, and
a rational value $u/d$ would imply $p^d=q^u$ for positive integers
$u,d$, contrary to unique factorization.
By~\eqref{eq:oai}, $\mu(\alpha)=2$.

With $Q=q$, we have $q^{a\alpha+b}=p^a q^b$. The two increasing
enumerations agree term by term, and $R_i=\rho_i$ whenever
$n_i>\e$. Theorem~\ref{thm:main} gives $A_k\to1$.

For $i\ge1$, let $v_i$ indicate $n_i>\e$ and $\rho_i\ge0$ together,
and let $w_i$ indicate $\rho_i\ge0$.
Both are eventually $1$ by Lemma~\ref{lem:kept}. Since $0\notin J_k$,
\[
 \frac1k\sum_{i=1}^k v_i\rho_i=A_k\,\frac{\#J_k}{k}\longrightarrow1 .
\]
Replacing $v_i$ by $w_i$ changes this average by $O(1/k)$.
Dividing by $\#I_k/k\to1$ proves the assertion. This also accounts
for the possible initial term $n_1=2$.
\end{proof}

\section{Formal verification}\label{sec:lean}

The proof was checked with Lean 4.34.1 and Mathlib at revision
\code{d13f23b723b8}. The general result uses only Mathlib and local
lemmas. The ancillary files give the full revisions, source code and
build instructions. The following declarations identify the main steps.

\medskip
\begin{center}
\small
\renewcommand{\arraystretch}{1.32}
\setlength{\tabcolsep}{9pt}
\begin{tabular}{@{}ll@{}}
\hline
\textbf{Mathematical statement} & \textbf{Lean declaration}\\
\hline
Enumeration of $\LL_\alpha$ & \code{GapMean.enumerates}\\
Relative gap identity \eqref{eq:R} & \code{GapMean.relative\_score}\\
Cutoff correspondence & \code{GapMean.prefix\_eq}, \code{GapMean.sample}\\
Limits in \eqref{eq:limits} & \code{GapMean.endpoints}\\
Convergence criterion & \code{GapMean.limit\_iff}\\
Change of initial terms & \code{MeanGap.transfer}\\
Corollary~\ref{cor:prime} given the exponent & \code{MeanGap.from\_general}\\
Corollary~\ref{cor:prime} for primes & \code{MeanGap.prime\_corollary}\\
\hline
\end{tabular}
\end{center}
\medskip

Both limits are taken in the extended reals. The curve-period theorem
enters only in the last step, where we apply the irrationality
exponent assertion of~\cite{OAI} to the ratio of two logarithms.
The final declaration assumes only the primality of $p,q$ and the
inequality $p<q$.

\subsection*{Use of generative AI}
OpenAI Codex assisted with identifying the problem, developing
the conjecture and proof, searching the literature, drafting and
revising the manuscript, and writing, debugging and checking the
Lean formalization. The mathematical result used in~\eqref{eq:oai}
is cited separately.

\end{document}